\documentclass[11pt]{article}
\usepackage[letterpaper,hmargin=1in,vmargin=0.9in]{geometry}
\usepackage[T1]{fontenc}
\usepackage{lmodern,amsmath,amssymb,amsthm,booktabs,microtype}
\usepackage{tikz}
\usetikzlibrary{calc,arrows.meta}
\usepackage[font=small,labelfont=bf,labelsep=period]{caption}
\definecolor{ink}{HTML}{254D70}
\definecolor{capred}{HTML}{B04A3D}
\definecolor{sector}{HTML}{147F83}
\definecolor{extra}{HTML}{CA8B30}
\usepackage[colorlinks=true,allcolors=ink]{hyperref}
\hypersetup{pdftitle={A counterexample to Oertel's conjecture on mixed-integer centerpoints},
  pdfauthor={Hongyu Cheng and Phillip Kerger}}
\newcommand{\R}{\mathbb{R}}
\newcommand{\Z}{\mathbb{Z}}
\newcommand{\1}{\mathbf{1}}
\DeclareMathOperator{\conv}{conv}
\newtheorem{theorem}{Theorem}
\newtheorem{lemma}[theorem]{Lemma}
\title{\vspace{-1.5em}A counterexample to Oertel's conjecture\\on mixed-integer centerpoints}
\author{Hongyu Cheng\thanks{Department of Applied Mathematics and Statistics, Johns Hopkins University, Baltimore, MD 21218, USA. \texttt{hongyucheng@jhu.edu}.}
\and Phillip Kerger\thanks{Department of Industrial Engineering and Operations Research, University of California, Berkeley, USA. \texttt{kerger@berkeley.edu}.}}
\date{}

\begin{document}
\maketitle
\vspace{-1.7em}

\begin{abstract}
Oertel conjectured that every convex body in $\R^n\times\R^d$ of positive mixed-integer volume
contains a point of $\Z^n\times\R^d$ such that every closed halfspace containing this point
captures at least a $2^{-n}(d/(d+1))^d$ fraction of the mixed-integer volume.
We disprove the conjecture by constructing a rational polytope with $13$ integer and $5$ continuous variables.
The required volume computations reduce to finding the areas of three triangles.
By rescaling the fibers, we obtain counterexamples for all $n\ge13$ and $d\ge5$.
The same construction refutes even the weaker bound $2^{-n}/e$ for all $n\ge13$ and $d\ge10^6$.
\end{abstract}

\section{Introduction}

Suppose we wish to minimize a convex function $f$ over a convex body.
A nonzero subgradient $g$ at a query point $x$ tells us that $f(y)\ge f(x)$ for any $y$ with
$g^\top(y-x)\ge0$. Thus, in searching for a strictly better point than $x$, we may discard
the entire halfspace induced by the subgradient. Where should we query $f$ to guarantee that we can discard a
large fraction of the volume of the possible solutions, regardless of the direction of $g$?

By Gr\"unbaum's inequality~\cite{Grunbaum}, any closed halfspace containing the centroid of a
convex body in $\R^d$ contains at least a $\Gamma_d=(d/(d+1))^d$ fraction of its volume. 
If some variables are constrained to take integer values, the centroid may no longer
be an admissible query point, and Gr\"unbaum's inequality no longer gives such a guarantee. How much of the mixed-integer volume can we guarantee
to discard with one subgradient query in this case?

For positive integers $n,d$ and a Borel set $E\subseteq\R^n\times\R^d$, let
$E_z=\{x\in\R^d:(z,x)\in E\}$ denote the {\em fiber} over the base $z\in\Z^n$.
The {\em mixed-integer volume} of $E$ is $\mu(E)=\sum_{z\in\Z^n}|E_z|$, where
$|\cdot|$ denotes $d$-dimensional volume.

For a convex body $C\subseteq\R^n\times\R^d$ with $\mu(C)>0$, write $S=C\cap(\Z^n\times\R^d)$.
The {\em halfspace depth} of $p\in S$~\cite{CB,three} and the {\em Oertel radius} of
$S$~\cite{CS} are given by
\[
 h_S(p)=\inf_{H\ni p}\mu(S\cap H),\qquad
 \mathcal{F}(S)=\frac{1}{\mu(S)}\max_{p\in S}h_S(p),
\]
where $H$ ranges over closed halfspaces. Since $h_S$ is upper semicontinuous and $S$ is
compact, the maximum is attained. A maximizer is called a {\em centerpoint}.
Thus $\mathcal{F}(S)$ is the fraction of the mixed-integer volume that a cutting-plane
method can guarantee to discard by querying a centerpoint~\cite{BO}.

\paragraph{Oertel's conjecture.}
Using the mixed-integer Helly theorem, Oertel~\cite[Theorem~4.1.19]{Oertel} proved that
$\mathcal{F}(S)\ge 2^{-n}/(d+1)$. His conjecture~\cite[Conjecture~4.1.20]{Oertel}
replaces $1/(d+1)$ by the sharp continuous bound $\Gamma_d$ and asserts that
\[
  \mathcal{F}(S)\ge 2^{-n}\Gamma_d.
\]

For insight into this particular conjectured bound, consider the product of $[0,1]^n$ with a $d$-simplex, so that
$S$ consists of $2^n$ copies of the simplex, one over each vertex of the cube~\cite{CS}.
At each point there is a halfspace that cuts off a $\Gamma_d$ fraction of the simplex copy it lies in
and does not cut off anything from all the others. At the centroid of each copy this is the smallest possible
fraction by Gr\"unbaum's inequality. Thus the conjecture asserts that this is the extreme case.

The distinction between the two bounds matters for the information complexity of
mixed-integer convex optimization~\cite{Basu,BJKM}. If each cut discards at least
a fraction $\delta$ of the current volume, then after $k$ cuts at most a fraction
$(1-\delta)^k$ remains. Oertel's theorem therefore gives a bound of $O(2^n(d+1))$
centerpoint queries to halve the volume. Since $\Gamma_d$ decreases to $1/e$, the
conjecture would reduce this bound to $O(2^n)$, independently of the number of
continuous variables.

\paragraph{Progress towards the conjecture.}
Several recent works have established Oertel's conjecture under additional assumptions. In fact, we ourselves initially believed the conjecture to be true and set out to prove it affirmatively.

Let $K$ be the projection of $C$ onto the $n$ integer coordinates. When $K$ is large
enough, one can compare mixed-integer volume with ordinary volume and apply
Gr\"unbaum's inequality in dimension $n+d$. Basu and Oertel~\cite[Theorem~3.6]{BO}
proved the conjecture for $K$ of sufficiently large {\em lattice width}, the minimum
length of the interval $\{u^\top z:z\in K\}$ over nonzero $u\in\Z^n$.
Cristi and Salas~\cite{CS} reduced the required width from exponential in $n$ to
polynomial in $n$ and $d$, showing that $A d^2n^5$ suffices for an absolute constant $A$.

Cheng and Basu~\cite[Theorem~2.4]{CB} obtained a threshold linear in $n+d$ for the
radius of an inscribed cube. If $K$ contains a translate of $[-r,r]^n$ with
$r\ge 3e(n+d)$, then $\mathcal{F}(S)\ge 1/(2e)$. This implies the conjectured bound
for $n\ge2$ and the weaker bound $2^{-n}/e$ for every $n\ge1$.

When at most $2^n$ fibers have positive volume, a largest one accounts for at least
a $2^{-n}$ fraction of the total. Gr\"unbaum's inequality within that fiber also gives
the conjectured bound at its centroid. With one integer variable, the first case beyond
this argument is that of three fibers. For $d=2$, Cheng and Basu~\cite[Theorem~1]{three}
proved the sharp bound $2/9$ in this case.

\paragraph{Our contributions.}
We disprove Oertel's conjecture with an $18$-dimensional rational polytope.

\begin{theorem}\label{thm:main}
There exists a full-dimensional rational polytope $C\subseteq\R^{13}\times\R^5$ such that
the set $S=C\cap(\Z^{13}\times\R^5)$ satisfies
\[
 \mathcal{F}(S)=\frac{25\,000}{2^{13}\cdot 25\,000+32}\,\Gamma_5<2^{-13}\Gamma_5.
\]
\end{theorem}
The idea behind our construction is to modify the product example described above. We replace one of its \(2^{13}\) simplices by a collection of fibers of slightly larger total volume and move some of the remaining simplices to new integer bases. We arrange these fibers so that three halfspaces cover them, while each halfspace captures less volume than the depth of the centroid of one of the remaining simplices. In this way, we increase the total mixed-integer volume without increasing the maximum halfspace depth.

The violation is small, but it persists in higher dimensions. Since $\Gamma_d$ decreases to $1/e$ as $d$
grows, one can ask whether at least $\mathcal{F}(S)\ge2^{-n}/e$ holds for every $C$~\cite{CB,CS}.
The polytope in Theorem~\ref{thm:main} satisfies this weaker bound. Using the same three cuts and
rescaling the fibers, we obtain counterexamples for all $n\ge13$ and $d\ge5$, which also violate the weaker bound for large $d$.

\begin{theorem}\label{thm:large}
Let $n\ge13$. For every $d\ge5$ there exists a full-dimensional rational polytope
$C\subseteq\R^n\times\R^d$ such that $S=C\cap(\Z^n\times\R^d)$ satisfies
$\mathcal{F}(S)<2^{-n}\Gamma_d$. For every $d\ge10^6$ there exists such a polytope with
$\mathcal{F}(S)<2^{-n}/e$.
\end{theorem}

Sections~\ref{sec:sharp} and~\ref{sec:large} prove Theorems~\ref{thm:main} and~\ref{thm:large},
respectively. Our \href{https://github.com/Hongyu-Cheng/weak-oertel-conjecture/blob/main/research/sharp-dimension-17/README.md}{repository}~\cite{graph}
gives a more involved counterexample to Oertel's conjecture with $n=12$ and $d=5$.

While Oertel's conjecture is resolved through our examples, the differences between the conjectured bounds and the constants derived from our counterexamples are quite small. However, the examples leave open whether the dependence on the number of continuous variables can be eliminated altogether.

\paragraph{A weak form of Oertel's conjecture.}
Does there exist an absolute constant $c>0$ such that for all positive integers $n,d$
and every convex body $C\subseteq\R^n\times\R^d$ with $\mu(C)>0$,
\[
  \mathcal{F}\bigl(C\cap(\Z^n\times\R^d)\bigr)\ge c\,2^{-n}\,?
\]
Theorem~\ref{thm:large} rules out $c=1/e$, but any positive constant would suffice
to halve the search volume in $O(2^n)$ centerpoint queries. A counterexample to
this weaker conjecture would require a sequence with $2^n\mathcal{F}(S)$ tending
to zero, and hence $d$ tending to infinity by Oertel's lower bound.

\section{A counterexample in dimension 18}\label{sec:sharp}

\paragraph{The product example.}
We first recall why $\mathcal{F}(S)=2^{-n}\Gamma_d$ when $C$ is the product of $[0,1]^n$ with a
$d$-simplex, since our construction modifies this example. At any point of a $d$-simplex, some
barycentric coordinate is at least $1/(d+1)$. The part of the simplex where this coordinate is at
least $1/(d+1)$ is a copy of the simplex scaled by $d/(d+1)$ about the corresponding vertex. Thus
every point of a $d$-simplex lies in a halfspace that cuts off exactly a $\Gamma_d$ fraction of it.
The following lemma extends such a cut to a halfspace of $\R^n\times\R^d$ that misses all other fibers.

\begin{lemma}\label{lem:tilt}
Let $C\subseteq\R^n\times\R^d$ be a polytope, let $z\in\Z^n$ be a vertex of its projection onto
$\R^n$, and let $\ell$ be an affine function on $\R^d$. Then there is a closed halfspace $H$ such
that $H_z=\{x:\ell(x)\ge0\}$ and $H$ misses the fiber of $C$ over every other integer base.
\end{lemma}

\begin{proof}
Choose a linear functional $u$ on $\R^n$ that is uniquely maximized at $z$ over the projection of $C$.
For $M>0$, the halfspace $\{(w,x):\ell(x)+M(u(w)-u(z))\ge0\}$ has the required section at $z$.
There are finitely many other nonempty integer fibers of $C$. Each of them is compact and lies over
a base $w$ with $u(w)<u(z)$, so the halfspace misses all of them when $M$ is sufficiently large.
\end{proof}

In the product example, the $2^n$ nonempty fibers have equal volume and lie over the vertices of the
cube. Hence the depth of every point is at most a $\Gamma_d$ fraction of the volume of one fiber,
and Gr\"unbaum's inequality gives equality at the centroid of any fiber.

\paragraph{Replacing one simplex.}
To go below this value, we still use $2^n-1$ large simplices of equal volume, possibly over
other bases, and replace the last one by a collection of other fibers. The new fibers should have larger total volume than the simplex they replace, and yet
be covered by halfspaces that each capture at most a $\Gamma_d$ fraction of one simplex. We need more
than $2^n$ fibers for this, since otherwise Gr\"unbaum's inequality at the centroid of a largest fiber
gives $\mathcal{F}(S)\ge 2^{-n}\Gamma_d$. But then two of the bases agree modulo $2$, and by convexity the
fiber over their midpoint contains the average of the two fibers. To make all such midpoints coincide,
we place one large simplex over a base $z$ in each
nonzero parity class and place small fibers only over some of the opposite bases $-z$. Any two
distinct bases of the same parity then have midpoint zero. By choosing all the bases from
$\{0,1\}^n\cup\{0,-1\}^n$, we will ensure that only the fiber over the origin can grow when we take the
convex hull.

Take $n=13$ and $d=5$. We refer to $|C_z|$ and $\mu(S\cap H)$ as the masses of the fiber over $z$ and
the halfspace $H$, respectively. Suppose that each large simplex has mass $25\,000$. Since $2\Gamma_5<1$, we need at least three halfspaces to cover the new fibers.
Table~\ref{tab:mass} shows how three of them suffice.

\begin{table}[!ht]
\centering
\caption{The fibers of $C$ and their contributions to the mass of each halfspace.}
\label{tab:mass}
\begin{tabular}{@{}lrrrrr@{}}
\toprule
Fibers & Number & Mass per fiber & In $H_1$ & In $H_2$ & In $H_3$\\
\midrule
Large simplices & $2^{13}-1$ & $25\,000$ & $0$ & $0$ & $0$\\
Over the origin & $1$ & $14\,580$ & $6\,561$ & $6\,561$ & $6\,561$\\
Small, group $1$ & $268$ & $13$ & $3\,484$ & $0$ & $0$\\
Small, group $2$ & $268$ & $13$ & $0$ & $3\,484$ & $0$\\
Small, group $3$ & $268$ & $13$ & $0$ & $0$ & $3\,484$\\
\midrule
\multicolumn{3}{@{}l}{Total mass in each halfspace} & $10\,045$ & $10\,045$ & $10\,045$\\
\bottomrule
\end{tabular}
\end{table}

The fiber over the origin and the small fibers have total mass $14\,580+3\cdot3\,484=25\,032$.
Thus we gain $32$ units of mass over the simplex that we replace, while each halfspace has mass
$10\,045<25\,000\Gamma_5$. It remains to construct a polytope with the fibers and halfspaces in
Table~\ref{tab:mass}.

\paragraph{Three lines in a triangle.}
We cut all the fibers from scaled copies of $B=\conv(0,e_1,\ldots,e_5)$, where we choose units so that
$|B|=60$. Here and below, $e_j$ denotes a standard unit vector in the space given by the context.
For $j=1,2,3$, let $g_j(x)=3x_j-2x_{j+1}-x_{j+2}$ with indices read cyclically modulo 3. Since $g_1+g_2+g_3=0$,
the three halfspaces $g_j(x)\ge0$ cover $\R^5$. Let
\[
 T_j=\{x\in B:g_i(x)\le0\text{ for }i\ne j\},\qquad
 U_j=\{x\in T_j:x_{j+1}\le x_{j+2}\}.
\]
Up to boundaries, $T_j$ is the part of $B$ covered only by the $j$-th halfspace, and we will see that
$U_j$ is a simplex. We use $5U_j$ for the large simplices, $T_j$ for the small fibers in group $j$ and
$3B$ for the fiber over the origin. We will place each small fiber $T_j$ opposite a large simplex $5U_j$.
The scale over the origin then cannot be smaller than $3$, the average of $5$ and $1$, since the midpoint of
$(z,5e_j)$ and $(-z,e_j)$ is $(0,3e_j)$.

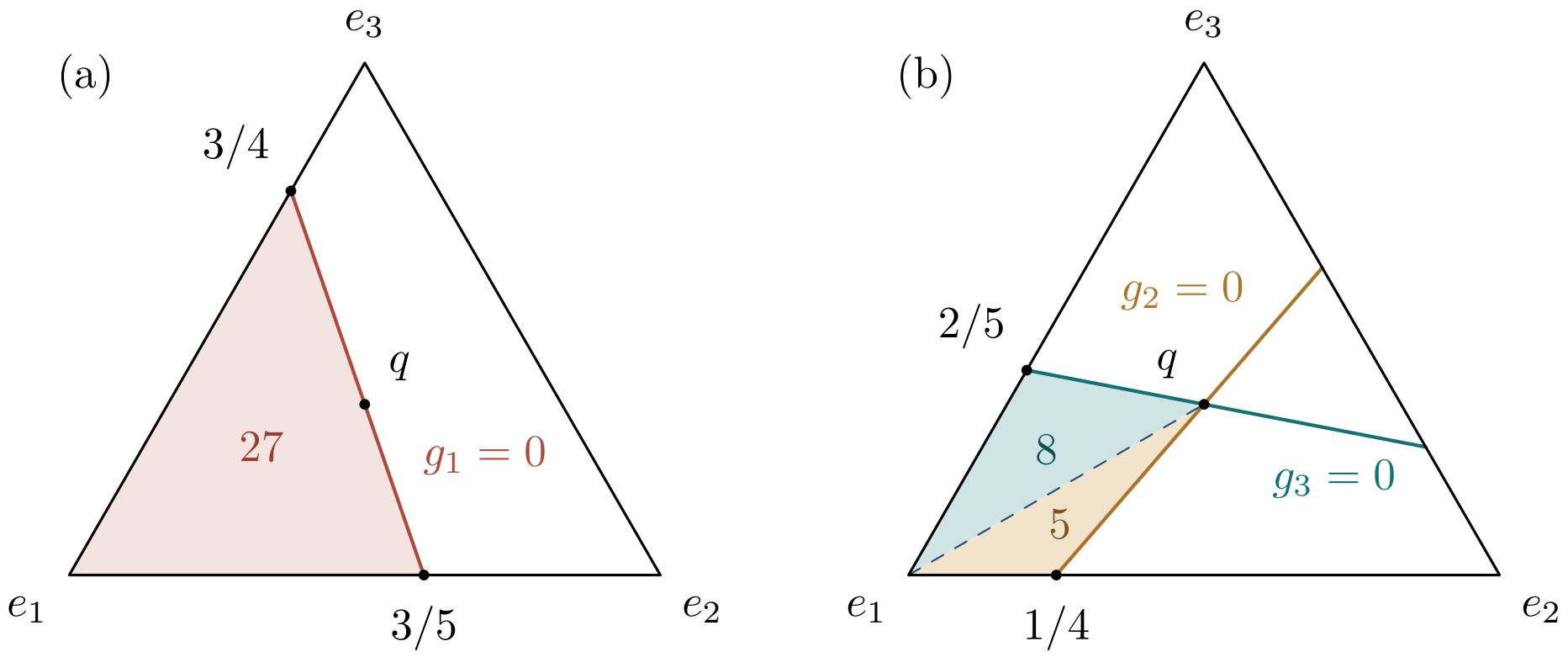
\begin{figure}[!ht]
\centering
\begin{tikzpicture}[x=4.65cm,y=4.65cm,font=\small,line join=round,line cap=round]
  \foreach \i/\tag in {0/a,1/b}{
    \begin{scope}[shift={(\i*1.42,0)}]
      \coordinate (A) at (0,0);
      \coordinate (B) at (1,0);
      \coordinate (C) at (.5,{sqrt(3)/2});
      \coordinate (G) at (barycentric cs:A=1,B=1,C=1);
      \node[anchor=north west] at (-.05,.91) {(\tag)};
      \ifnum\i=0
        \coordinate (P) at ($(A)!.6!(B)$);
        \coordinate (Q) at ($(A)!.75!(C)$);
        \fill[capred!15] (A)--(P)--(Q)--cycle;
        \node[capred!85!black] at (.325,.2165) {$27$};
        \draw[capred,thick] (P)--(Q) node[pos=.31,right=5pt] {$g_1=0$};
        \node[below=3pt] at (P) {$3/5$};
        \node[above left=1pt] at (Q) {$3/4$};
      \else
        \coordinate (P) at ($(A)!.25!(B)$);
        \coordinate (Q) at ($(A)!.4!(C)$);
        \fill[sector!21] (A)--(Q)--(G)--cycle;
        \fill[extra!24] (A)--(P)--(G)--cycle;
        \draw[extra!85!black,thick] (P)--($(B)!.6!(C)$) node[pos=.79,above left=1pt] {$g_2=0$};
        \draw[sector!90!black,thick] (Q)--($(B)!.25!(C)$) node[pos=.77,below=3pt] {$g_3=0$};
        \node[sector!65!black] at (.233,.212) {$8$};
        \node[extra!60!black] at (.256,.086) {$5$};
        \draw[ink,dashed] (A)--(G);
        \node[below=3pt] at (P) {$1/4$};
        \node[above left=1pt] at (Q) {$2/5$};
      \fi
      \draw[semithick] (A)--(B)--(C)--cycle;
      \foreach \v in {P,Q,G} \fill (\v) circle (1.2pt);
      \node[below left=1pt] at (A) {$e_1$};
      \node[below right=1pt] at (B) {$e_2$};
      \node[above=2pt] at (C) {$e_3$};
      \ifnum\i=0
        \node[above right=1.5pt] at (G) {$q$};
      \else
        \node[above left=2pt] at (G) {$q$};
      \fi
    \end{scope}
  }
\end{tikzpicture}
\caption{The face $\Delta=\conv(e_1,e_2,e_3)$ with centroid $q$. Give $\Delta$ area $60$ and measure
fractions along the two edges from $e_1$. (a) The part where $g_1\ge0$ has area $27$.
(b) The two shaded triangles form $T_1\cap \Delta$. The triangle of area $8$ is $U_1\cap \Delta$.}
\label{fig:triangle}
\end{figure}

All the cuts pass through $0,e_4,e_5$. Thus each piece of $B$ is obtained from the
corresponding piece of $\Delta=\conv(e_1,e_2,e_3)$ by taking successive pyramids with
apices $0,e_4,e_5$. The heights agree at each step, so it suffices to compute the areas
in Figure~\ref{fig:triangle}.

In Figure~\ref{fig:triangle}(a), the values $3,-2,-1$ of $g_1$ at $e_1,e_2,e_3$ give the area
$60(3/5)(3/4)=27$. In Figure~\ref{fig:triangle}(b), the lines $g_2=0$ and $g_3=0$ cut the two edges at
fractions $1/4$ and $2/5$ from $e_1$ and meet at the centroid $q$. The distance from $q$ to each edge is one
third of the corresponding altitude, so the two areas are $60(1/4)/3=5$ and $60(2/5)/3=8$.

The line $x_2=x_3$ through $e_1$ and $q$ separates these two triangles, and the one of area $8$ is
$U_1\cap\Delta$. Taking successive pyramids over it shows that $U_1$ is a $5$-simplex. By cyclic symmetry,
\begin{equation}\label{eq:pieces}
 |B|=60,\qquad |B\cap\{g_j\ge0\}|=27,\qquad |T_j|=13,\qquad |U_j|=8.
\end{equation}
In particular, $5U_j$ has mass $8\cdot 5^5=25\,000$ and $3B$ has mass $60\cdot 3^5=14\,580$.
Each cut on $3B$ captures mass $27\cdot 3^5=6\,561$. With $m$ small fibers per group, the new fibers
have the required total mass and the halfspaces are light enough if
\[
 14\,580+3\cdot 13m>25\,000\qquad\text{and}\qquad 6\,561+13m\le25\,000\Gamma_5.
\]
These inequalities require $m\ge268$ and $m\le268$, respectively, so we take $m=268$. This tight margin is
the reason for the skewed coefficients of $g_j$. With the symmetric choice $2x_j-x_{j+1}-x_{j+2}$ and the
same scales, the volumes $27,13,8$ become $80/3,40/3,20/3$, and the two inequalities require $m\ge157$ and $m\le141$, so no $m$ works.

\paragraph{The integer bases.}
We now extend the three cuts to halfspaces of $\R^{13}\times\R^5$. Up to boundaries, $H_j$ should miss the
large simplices, cut the fiber over the origin along $g_j=0$, and contain the small fibers in group $j$
but no others. To this end, we translate the cuts by amounts depending linearly on the integer variables.
For $z=(y,a_1,a_2)\in\R^{11}\times\R^2$, let
\[
 \tau(z)=\left(\sum_{i=1}^{11}y_i-4a_1-4a_2\right)\1+(0,a_1,a_2),\qquad
 H_j=\{(z,x):g_j(x)\ge20\tau_j(z)\},
\]
where $\1$ is the all-ones vector. Since $|g_j|<20$ on $5B$ and $\tau_j(z)$ is integral
for integer $z$, the section of $H_j$ at $z$ misses $5B$ if $\tau_j(z)>0$, contains it if
$\tau_j(z)<0$, and gives the original cut if $\tau_j(z)=0$.

The three entries of $\tau(z)$ have a common term and differ only in the added terms $0,a_1,a_2$. For a nonzero
$v\in\{0,1\}^{13}$, the entries of $\tau(v)$ are therefore integers differing by at most one, and they
cannot all vanish. Thus exactly one of $v,-v$ has a nonnegative image under $\tau$.
Let $Z_+$ consist of the $2^{13}-1$ bases chosen this way. Over each $z\in Z_+$ we place a large
simplex $5U_j$ for some $j$ with $\tau_j(z)>0$. Then $H_j$ misses this simplex, and for $i\ne j$ the
halfspace $H_i$ meets it at most in its boundary, since $g_i\le0$ on $U_j$ and $\tau_i(z)\ge0$.

For the small fibers in group $j$ we want $268$ bases with image $-e_j$. To see how we chose the
coefficient $4$ and the length of $y$, replace $4$ by $k$ and allow the length of $y$ to vary. The common term
vanishes at $(y,1,0)$ and $(y,0,1)$ if $y$ has $k$ ones, and it equals $-1$ at $(\1-y,1,1)$ if $\1-y$ has $2k-1$ ones.
The same binary vectors $y$ then serve all three groups, and they have length $3k-1$. Since we need $268$ of them and
$\binom{8}{3}=56<268\le330=\binom{11}{4}$, we take $k=4$, which gives $11+2=13$ integer variables.
Each binary vector $y$ with four ones now gives one base of each kind, namely
\[
 \tau(\1-y,1,1)=-e_1,\qquad \tau(-y,-1,0)=-e_2,\qquad \tau(-y,0,-1)=-e_3.
\]
Choose any $268$ of these $330$ vectors $y$ and let $Z_1,Z_2,Z_3$ be the resulting sets
of bases. Over each $z\in Z_j$ we place the small fiber $T_j$. The opposite base $-z$ has image $e_j$, so
it belongs to $Z_+$ and carries the simplex $5U_j$.

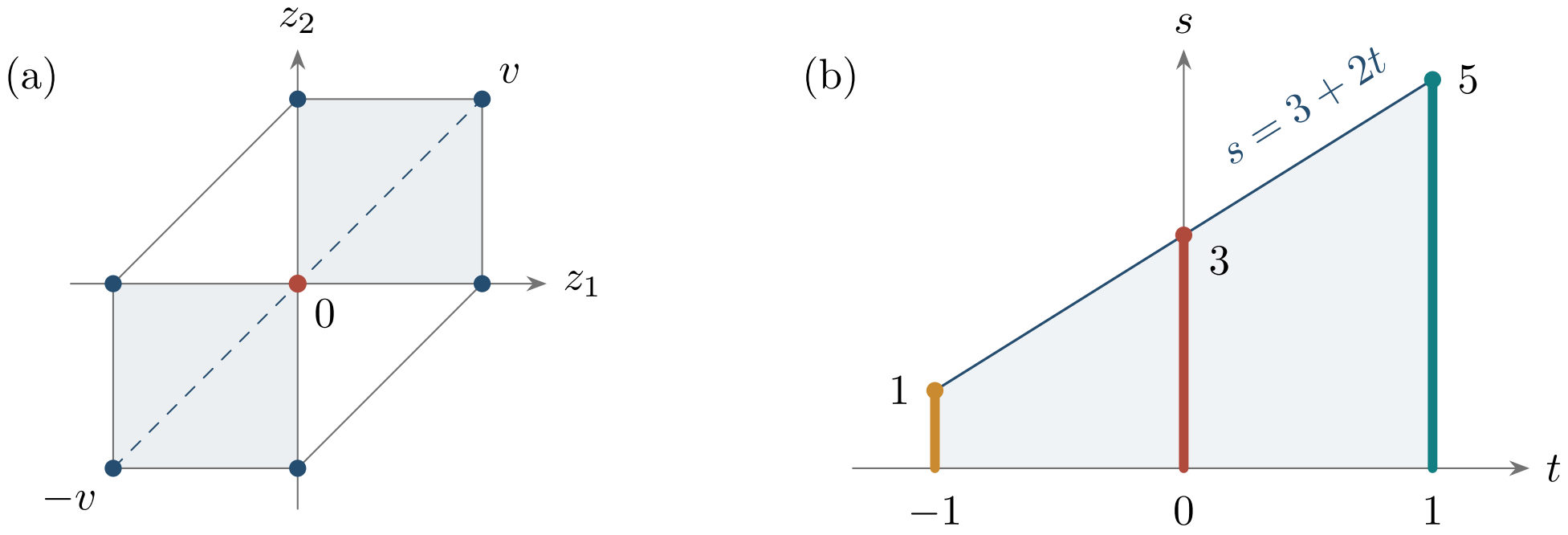
\begin{figure}[!ht]
\centering
\begin{tikzpicture}[font=\small, line cap=round,line join=round,>=Stealth]
  \begin{scope}[x=1.52cm,y=1.52cm]
    \node[anchor=north west] at (-1.68,1.32) {(a)};
    \fill[ink!9] (0,0) rectangle (1,1);
    \fill[ink!9] (0,0) rectangle (-1,-1);
    \draw[black!55] (1,0)--(1,1)--(0,1)--(-1,0)--(-1,-1)--(0,-1)--cycle;
    \draw[black!55,->] (-1.23,0)--(1.35,0) node[right,black] {$z_1$};
    \draw[black!55,->] (0,-1.22)--(0,1.27) node[above,black] {$z_2$};
    \draw[ink,dashed] (-1,-1)--(1,1);
    \foreach \v in {(1,1),(1,0),(0,1),(-1,-1),(-1,0),(0,-1)} \fill[ink] \v circle (2pt);
    \fill[capred] (0,0) circle (2.1pt);
    \node[below right] at (0,0) {$0$};
    \node[above right] at (1,1) {$v$};
    \node[below left] at (-1,-1) {$-v$};
  \end{scope}
  \begin{scope}[xshift=7.3cm,yshift=-1.52cm,x=2.05cm,y=.64cm]
    \node[anchor=north west] at (-1.6,5.51) {(b)};
    \fill[ink!7] (-1,0)--(1,0)--(1,5)--(-1,1)--cycle;
    \draw[black!55,->] (-1.33,0)--(1.39,0) node[right,black] {$t$};
    \draw[black!55,->] (0,0)--(0,5.39) node[above,black] {$s$};
    \draw[ink,semithick] (-1,1)--(1,5) node[pos=.79,sloped,above=3pt] {$s=3+2t$};
    \foreach \u/\v/\col in {-1/1/extra,0/3/capred,1/5/sector}{
      \draw[\col,line width=2.25pt] (\u,0)--(\u,\v);
      \fill[\col] (\u,\v) circle (2pt);
      \node[below=3pt] at (\u,0) {$\u$};
    }
    \node[left=2pt] at (-1,1) {$1$};
    \node[right=2pt] at (0,2.67) {$3$};
    \node[right=2pt] at (1,5) {$5$};
  \end{scope}
\end{tikzpicture}
\caption{(a) The cubes $[0,1]^n$ and $[-1,0]^n$ and their convex hull for $n=2$. (b) A section of $C$ given by
$(z,x)=(tw,se_j)$, where $-w\in Z_j$. The vertical
segments over $t=-1,0,1$ show the scales of $T_j$, $3B$ and $5U_j$.}
\label{fig:bases}
\end{figure}

\paragraph{Taking the convex hull.}
Let $C$ be the convex hull of $\{0\}\times3B$ and all the sets $\{z\}\times5U_j$ and $\{z\}\times T_j$
placed above. This is a rational polytope of dimension $18$, since $3B$ has dimension $5$ and
$Z_+$ contains one of $e_i,-e_i$ for each standard unit vector of $\R^{13}$.

\begin{lemma}\label{lem:hull}
The nonempty integer fibers of $C$ are exactly the fibers placed above, and every base in
$Z_+\cup Z_1\cup Z_2\cup Z_3$ is a vertex of the projection of $C$ onto $\R^{13}$.
\end{lemma}

\begin{proof}
Suppose a convex combination of the bases gives a nonzero integer vector $z$.
Since the bases belong to $\{0,1\}^{13}\cup\{0,-1\}^{13}$, some coordinate of $z$ is
$1$ or $-1$. Every base with positive weight must have this same coordinate, so they all
belong to the same cube (Figure~\ref{fig:bases}(a)). An integer point in either cube is a vertex
of that cube. Thus every base with positive weight is equal to $z$. This proves the claim for
all nonzero bases.

It remains to check that the convex hull does not enlarge the fiber $3B$ over the origin. The sum of
the entries of $\tau$ is at least $1$ on $Z_+$ and equals $-1$ on each $Z_j$. Hence all the fibers
placed above satisfy
\begin{equation}\label{eq:scale}
 x\ge0,\qquad \sum_{i=1}^5 x_i\le 3+2\sum_{j=1}^3\tau_j(z),
\end{equation}
where the right-hand side is $3$ at the origin, at least $5$ on $Z_+$ and equal to $1$ on each $Z_j$
(Figure~\ref{fig:bases}(b)). These inequalities are linear in $(z,x)$, so they hold on $C$. At $z=0$
they give $C_0\subseteq3B$.
\end{proof}

\begin{proof}[Proof of Theorem~\ref{thm:main}]
We first verify Table~\ref{tab:mass}. The halfspace $H_j$ cuts off mass $6\,561$ from the fiber over
the origin and contains all the fibers over $Z_j$. It captures no mass from the large simplices, as
shown above, or from the fibers $T_i$ with $i\ne j$, where $\tau_j=0$ and $g_j\le0$. Thus each $H_j$ has
mass $6\,561+268\cdot13=10\,045$. Since $g_1+g_2+g_3=0$, the three halfspaces cover the fiber over the
origin, and they also cover all the small fibers. Hence every point in these fibers has depth at most $10\,045<25\,000\Gamma_5$.

Every point of a large simplex lies in a halfspace of $\R^5$ that cuts off a $\Gamma_5$ fraction of it.
By Lemmas~\ref{lem:tilt} and~\ref{lem:hull}, this cut extends to a halfspace that misses all other integer
fibers, so $h_S(p)\le25\,000\Gamma_5$ for every $p\in S$. At the centroid of any large simplex,
Gr\"unbaum's inequality gives equality. Dividing by $\mu(S)=2^{13}\cdot25\,000+32$ completes the proof.
\end{proof}

\section{Larger dimensions}\label{sec:large}

If we increase $d$ and keep the scales $5,3,1$, the large simplices soon outweigh all the other fibers,
since volumes grow with the $d$-th power of the scale. We therefore keep the triangle in
Figure~\ref{fig:triangle} and the rule for choosing the bases, but prescribe the masses of the
fibers instead of their scales. Let $A$ be the mass of a large simplex and $L$ the total mass of one
group of small fibers.

\begin{lemma}\label{lem:masses}
\postdisplaypenalty=10000
Let $d\ge3$, and suppose that $A>8$ and $L>0$ satisfy
\begin{equation}\label{eq:targets}
 27+L\le\Gamma_dA,\qquad \left(\frac{A}{8}\right)^{1/d}+\left(\frac{L}{330\cdot13}\right)^{1/d}\le2.
\end{equation}
Then there is a full-dimensional polytope $C\subseteq\R^{13}\times\R^d$ such that
$S=C\cap(\Z^{13}\times\R^d)$ satisfies
\begin{equation}\label{eq:radius}
 \mathcal{F}(S)=\frac{\Gamma_dA}{2^{13}A+(60+3L-A)}.
\end{equation}
\end{lemma}

\begin{proof}
Take $B=\conv(0,e_1,\ldots,e_d)$ and define $g_j,T_j,U_j$ as in Section~\ref{sec:sharp}.
Each additional vertex adds another pyramid, so the volumes in~\eqref{eq:pieces} are
unchanged in units for which $|B|=60$, and each $U_j$ is a $d$-simplex. Keep $\tau$ and
the three halfspaces $H_j$, and use all $330$ choices of $y$ for each group. Replace the fibers $3B$,
$5U_j$ and $T_j$ by $B$, $\alpha U_j$ and $\beta T_j$, respectively, where $8\alpha^d=A$ and
$330\cdot13\beta^d=L$.

Since $\alpha>1$ and $\alpha+\beta\le2$, all these fibers satisfy
$\sum_ix_i\le1+(\alpha-1)\sum_j\tau_j(z)$. With this inequality in place of~\eqref{eq:scale}, the proof of
Lemma~\ref{lem:hull} shows that the convex hull does not change any of the fibers. Moreover, $|g_j|<20$
on $\alpha B$ since $\alpha<2$. Each $H_j$ now has mass $27+L\le\Gamma_dA$, so the maximum depth is
$\Gamma_dA$ as in the proof of Theorem~\ref{thm:main}. The total mass is $(2^{13}-1)A+60+3L$.
\end{proof}

By~\eqref{eq:radius}, it suffices to have $60+3L>A$. We set $A=59+3L$ to gain one unit of mass.
The first inequality in~\eqref{eq:targets} now gives a lower bound $A\ge22/(3\Gamma_d-1)$ that increases
with $d$, while the second gives an upper bound. In each range of Table~\ref{tab:large} we take the least
positive integer $L$ satisfying the lower bound throughout the range. It suffices to check the second
inequality at the smallest $d$, since its left-hand side is convex in $t=1/d$ and equals $2$ at $t=0$.

\begin{table}[!ht]
\centering
\caption{Masses with $60+3L-A=1$. At the smallest $d$ in each row, the scales satisfy $\alpha<r$ and $\beta<2-r$.}
\label{tab:large}
\begin{tabular}{@{}lrrr@{}}
\toprule
Dimension & $A$ & $L$ & $r$\\
\midrule
$6\le d\le7$ & $125$ & $22$ & $19/12$\\
$8\le d\le15$ & $158$ & $33$ & $16/11$\\
$d\ge16$ & $215$ & $52$ & $16/13$\\
\bottomrule
\end{tabular}
\end{table}

\begin{proof}[Proof of Theorem~\ref{thm:large}]
Let $n=13$ first. Theorem~\ref{thm:main} covers $d=5$. For $d\ge6$, choose $A$ and $L$ from
Table~\ref{tab:large}. Since $\Gamma_d$ decreases to $1/e$, the first inequality in~\eqref{eq:targets}
follows from $49<125\Gamma_7$, $60<158\Gamma_{15}$ and $79<215/e$ in the three rows. For the second one, let
$d_0$ be the smallest dimension in the row. Then $A<8r^{d_0}$ and $L<330\cdot13(2-r)^{d_0}$, so the
inequality holds for $d_0$ and hence for all $d\ge d_0$. Lemma~\ref{lem:masses} now gives
\[
 \mathcal{F}(S)=\frac{\Gamma_dA}{2^{13}A+1}<2^{-13}\Gamma_d.
\]

For sufficiently large $d$, the last row also refutes the weaker bound, since $A$ is fixed there while
$\Gamma_d$ converges to $1/e$.
More precisely, $\mathcal{F}(S)<2^{-13}/e$ if and only if $2^{13}A(e\Gamma_d-1)<1$. Since
\[
 \log(e\Gamma_d)=1-d\log\left(1+\frac1d\right)=\int_0^1\frac{t}{d+t}\,dt<\frac{1}{2d}
\]
and $e^t<1/(1-t)$ for $0<t<1$, we have $e\Gamma_d-1<1/(2d-1)$. Thus $d\ge10^6$ suffices, as
$2^{13}\cdot215=1\,761\,280<2d-1$.
Our choices satisfy~\eqref{eq:targets} and the desired bounds on $\mathcal{F}(S)$ strictly, so we may perturb $\alpha$ and
$\beta$ to make the polytopes rational.

For $n>13$, take the product of $C$ with $[0,1]^{n-13}$. This multiplies $\mu(S)$ by $2^{n-13}$. As in
Lemma~\ref{lem:tilt}, every halfspace used above can be tilted in the new variables to meet only one of the
$2^{n-13}$ copies of $S$, so the maximum depth does not increase.
\end{proof}

\paragraph{Use of AI.}
We used GPT-6 Astra~\cite{astra} in Codex to find counterexamples with a fact graph~\cite{graph}
similar to that of Danus~\cite{danus}, Gemini~4 Neon~\cite{neon} to simplify the construction
for the $1/e$ bound, and GPT-6.3 Astra~\cite{astra63} to help derive the examples and write the proofs.

\end{document}